\documentclass{amsart}

\usepackage{amsthm}
\usepackage{amsmath}
\usepackage{amsfonts}
\usepackage{amssymb}
\usepackage{graphicx}
\usepackage{enumerate}
\usepackage{amsmath}
\usepackage{amsfonts}
\usepackage{textcomp}
\usepackage{listings}
\usepackage{multicol}
\usepackage{epigraph}
\usepackage{mathtools}
\usepackage{booktabs}
\usepackage{tikz-cd}
\usepackage[all]{xy}
\usepackage{eqnarray}
\usepackage[hidelinks]{hyperref}
\usepackage{faktor}
\usepackage[export]{adjustbox}
\usepackage{float}
\usepackage{pdfpages}
\usepackage[mathscr]{euscript}

\newtheorem{thm}{{\rm T\sc heorem}}[section]
\newtheorem{cor}[thm]{\rm C\sc orollary}

\newtheorem{prop}[thm]{\rm P\sc roposition}

\theoremstyle{definition}
\newtheorem{defn}[thm]{{\rm D\sc efinition}}
\newtheorem{rmk}[thm]{{\rm R\sc emark}}
\newtheorem{ex}[thm]{\rm E\sc xample}
\newtheorem*{acks}{Acknowledgments}
\newtheorem*{notation}{Notation}

\makeatletter
\xdef\dashlongrightarrow{\mathrel{\dabar@\dabar@\dabar@\dabar@
  \mathchar"0\hexnumber@\symAMSa 4B}}
\makeatother

\begin{document}

\title {The geometry of a Verra fourfold through its Pfaffian cubic model}
\author[Elena Sammarco]{Elena Sammarco}
\address{ICERM, Brown University, 121 S. Main St., Providence, RI 02903, USA}
\email{\href{mailto:elena_sammarco@icerm.brown.edu}{elena\_sammarco@icerm.brown.edu}}
\urladdr{}

\begin{abstract}
We exhibit explicit cubic forms defining a birational map from a general Pfaffian cubic fourfold $X$ in $\mathcal C_{2,3}$ to its associated Verra fourfold $V_4$, answering a question of Galluzzi and van Geemen~\cite{GalluzzivanGeemen26}. By varying a line in the plane contained in $X$, we obtain two families of rational surfaces in $V_4$ exchanged by the covering involution. Since each of these surfaces gives a rational section of the second projection, we obtain a direct geometric proof of the rationality of $V_4$.
\end{abstract}

\maketitle

\pagestyle{myheadings}\markboth{\textsc{Elena Sammarco}}{\textsc{The geometry of a Verra fourfold through its Pfaffian cubic model}}

\section{Introduction}

Let $X\subset\mathbb P^5$ be a smooth cubic fourfold containing a plane $P$. By intersecting $X$ with the three dimensional linear spaces containing $P$, we obtain a family of residual quadric surfaces parametrized by a plane. Another fourfold carrying such a family is a Verra fourfold $V_4$, namely the double cover of $\mathbb P^2\times\mathbb P^2$ branched along a smooth divisor of bidegree $(2,2)$. In this case a general fiber of either projection is the double plane branched along a smooth conic. The two projections of the branch threefold already appear in Verra's study of plane sextic curves, where the two conic bundles of a general threefold of bidegree $(2,2)$ explain why the Prym map for \'etale double covers of smooth plane sextics has degree two onto its image \cite[\S\S1, 2]{Verra04}. It is natural to ask when these constructions give the same quadric over the function field of the base, and, when this happens, how to pass from the coordinates of a point in $X$ to those of the corresponding point in $V_4$.

When the discriminant sextic is smooth, its double plane is a K3 surface parametrizing the two rulings of the quadrics, and the family of lines in the rulings determines a Brauer class on this K3 surface. For the Verra fourfold we denote this class by $\bar\gamma$. The corresponding line bundle $\gamma$ of order two lives on the sextic and records the two components of each singular branch conic. The relation between the discriminant cover, this class and the generic quadric is studied in \cite{APS15,BKK23}. Jacovskis, Meinsma and Moschetti characterize the rank three markings of Verra type and construct compatible Verra fourfolds \cite[Theorem~8.3 and Proposition~8.7]{JMM26}. In the notation of Yang and Yu \cite{YangYu23}, the corresponding general cubic fourfolds belong to the loci $\mathcal C_{2,n}$, for $n\geq2$. Galluzzi and van Geemen give a description of the first two cases \cite{GalluzzivanGeemen26}. For $n=2$ the cubic contains two planes meeting in a point and the product of the two projections is generically of degree two onto $\mathbb P^2\times\mathbb P^2$, and the associated double cover gives their birational model. For $n=3$ the general cubic fourfold is Pfaffian and contains a unique plane. In their Theorem~3.12, the authors determine the branch equation of the associated Verra fourfold, and in their introduction they point out that an explicit birational map in this case was still missing.

Our first purpose is to give this map and its inverse. By comparing the two quadratic equations, we find a projectivity of the fibers which has a simple interpretation along the exceptional divisor of the blowup of $X$ in $P$: above a general point $u$ of the base, the exceptional divisor cuts out a conic in $P$ and the Pfaffian presentation determines a point $p(u)$ in the same plane. We identify the second plane $\mathbb P^2_y$ with the dual plane $P^\vee$. By joining a point of the conic to $p(u)$, we therefore obtain a point of $\mathbb P^2_y$ representing that line in $P$. The two intersections of this line with the conic account for the two sheets of the cover. The same construction extends to the whole generic quadric and gives the cubic forms of Theorem~\ref{phi}.

Our second purpose is to describe what this correspondence tells us about the geometry of the two fourfolds. After choosing a general line $\ell\subset P$, we obtain two conjugate surfaces $R_+$ and $R_-$ in $V_4$, each embedded in the $\mathbb P^8$ it spans, by plane quartics passing through three fixed points and having multiplicity at least two at a fourth fixed point. Both surfaces are bisections of the first projection and provide rational sections of the second. The inverse map distinguishes them, since $R_+$ recovers $\ell$ and $R_-$ maps with degree three to $P$. In the other direction, we follow the images of a linear surface section of $X$ and of two surfaces arising from its Pfaffian presentation, namely a quartic scroll and a quintic del Pezzo surface, and determine the action of the graph on the rank three algebraic lattice of a very general member. The plane itself lies in the indeterminacy locus together with an elliptic ruled surface of degree six. The common resolution allows us to follow the class of the plane even though the map is undefined at every point of it. In Proposition~\ref{graph} we express the correspondence in an integral basis on the Verra fourfold given by the three products of the two hyperplane classes and the class of $R_+$. This also allows us to compare the action of the graph with the strict transform of a surface. In the converse direction, Proposition~\ref{reconstruct} gives a partial recognition criterion for these Verra fourfolds. From the two plane systems of a marked surface and a nondegenerate incidence relation we recover a Pfaffian equation. If the recovered coefficients lie in the open set of the forward construction, the resulting cubic fourfold is smooth and the correspondence with the given Verra fourfold is the one of Theorem~\ref{phi}.

The Pfaffian cubic fourfolds considered here contain a plane and hence belong to $\mathcal C_8\cap\mathcal C_{14}$ \cite{Hassett16}. They are therefore rational, since every smooth member of $\mathcal C_{14}$ is rational by \cite{BRS19}. For a very general member of our family the residual quadric fibration has no rational section \cite{ABBVA14,Hassett99}. For Verra fourfolds, the very general complex member is irrational \cite[Corollary~28]{Guéré26}, although rational members are dense in the complex topology by the result of Paulsen for quadric bundles of type $(0,2,2,2)$ \cite[Theorem~1.1]{Paulsen21}. Explicit rational families arise from reducible quadric fibers in the constructions of Camere, Kapustka, Kapustka and Mongardi \cite[Proposition~6.3 and Corollary~6.4]{CKKM19}, and from the splitting of the inverse image of the diagonal in the construction of Kapustka, Kapustka and Moschetti \cite[Proposition~4.1]{KKM20}. For our family either of the surfaces $R_\pm$ supplies a point of the generic quadric of the second projection: in this way, Corollary~\ref{rational} gives a proof of the rationality of $V_4$ directly from its branch equation, independently of the rationality of $X$.

For odd $n$, Singh proves that the second projection of a compatible Verra fourfold admits a rational section under the hypotheses of \cite[Proposition~3.7]{Singh26} and that every smooth cubic fourfold in $\mathcal C_{2,n}$ is rational \cite[Theorem~3.10]{Singh26}. In Section~\ref{surfaces-X} we explain the role of this parity condition by comparing the two discriminant K3 surfaces.

The paper is organized as follows. In Section~\ref{base-projection}, we compare the two quadric fibrations and give explicit formulas for the birational map $\Phi$ and its inverse. We conclude the section by describing a second map $\Psi$ obtained by composing $\Phi$ with a fiberwise involution. In Section~\ref{surfaces}, we construct two families of rational surfaces in $V_4$, use them to prove the rationality of $V_4$ and determine their images under $\Phi^{-1}$. In Section~\ref{surfaces-X}, we follow the images under $\Phi$ of the surfaces contained in $X$ and use a common resolution to compute the action of its graph on their classes. Finally, in Section~\ref{converse}, we show how to recover a Pfaffian presentation from the two plane systems of a marked surface in $V_4$ satisfying the incidence condition of Definition~\ref{incidence}.

\begin{acks}
This material is based upon work supported by the National Science Foundation under Grant No.~DMS-2424556 while the author was in residence at the Institute for Computational and Experimental Research in Mathematics in Providence, RI, during the Computations on K3 Surfaces and Related Varieties semester program.

AI (ChatGPT) helped with editing and references. It also helped in computing the intersection numbers and the integral algebraic classes in Corollary~\ref{surface-classes} and in Section~\ref{surfaces-X}.
\end{acks}

\section{The two quadric fibrations and the birational map}\label{base-projection}

Throughout the paper we work over $\mathbb C$. We recall the two families of fourfolds and fix the marking that specifies the plane of projection.

\begin{defn}\label{cubic-def}
A cubic fourfold $X$ is a cubic hypersurface in $\mathbb P^5$. It is Pfaffian if its equation is the Pfaffian of an alternating $6\times6$ matrix of linear forms. For a smooth $X$ with hyperplane class $h$, let $N^2(X)$ be the lattice of integral algebraic classes in $H^4(X,\mathbb Z)$ with the intersection form. For $n\geq2$ the locus $\mathcal C_{2,n}$ parametrizes smooth cubic fourfolds containing a plane $P$ and admitting a primitive isometric embedding of the lattice $M_{2,n}$ with Gram matrix
\[
 \begin{pmatrix}3&1&0\\1&3&2\\0&2&2n\end{pmatrix}
\]
in $N^2(X)$, sending the first two basis vectors to $h^2,[P]$. We denote the image of the third vector by $t$. Thus, $t$ has degree zero and intersects $P$ in degree two. At a very general point the marking generates $N^2(X)$ \cite[Corollaries~5.6 and~8.14]{YangYu23}.
\end{defn}

For $n=3$, Galluzzi and van Geemen identify this locus with the component $\mathcal D_2$ of $\mathcal C_8\cap\mathcal C_{14}$. Its general member contains a unique plane and a quartic scroll meeting that plane in degree two \cite[\S3 and Proposition~3.5]{GalluzzivanGeemen26}.

\begin{defn}
A Verra threefold is a smooth divisor $V_3=\{f(u,y)=0\}$ of bidegree $(2,2)$ in $\mathbb P^2_u\times\mathbb P^2_y$. The associated Verra fourfold $V_4$ is the double cover branched along $V_3$. We realize it in the total space of $\mathcal O(1,1)$ by the equation $\sigma^2+f(u,y)=0$. Thus, $(u,y,\sigma)$ and $(\lambda u,\mu y,\lambda\mu\sigma)$ represent the same point for $\lambda,\mu\in\mathbb C^*$. Its projective coordinates in $\mathbb P^9$ are $[(u_i y_j)_{0\leq i,j\leq2}:\sigma]$.
\end{defn}

\begin{notation}\leavevmode
\begin{enumerate}[(1)]
\item We write $[x':x'']=[x_0:x_1:x_2:x_3:x_4:x_5]$, where $x'$ and $x''$ are columns and $P=\{x'=0\}$. Under the identification $\mathbb P^2_y=P^\vee$, a point $[y]$ represents the line $ {}^tyx''=0$ in $P$. For columns $a,b$, their pairing is $ {}^tab$ and their cross product satisfies $ {}^t(a\times b)c=\det(a,b,c)$.
\item We take $A(z)=\left(\begin{smallmatrix}0&z_2&-z_1\\-z_2&0&z_0\\z_1&-z_0&0\end{smallmatrix}\right)$. The alternating blocks called $P,R$ in \cite[\S3.8]{GalluzzivanGeemen26} are $A(p),A(r)$, with $p={}^t(p_{23},-p_{13},p_{12})$ and $r={}^t(r_{23},-r_{13},r_{12})$. Their entries and those of the symmetric matrix $Q$ are linear forms in the first three coordinates.
\item We put $Q^*=\operatorname{adj}(Q)$, $D=\det Q$, $k=p\times r$, $\kappa={}^tpQr$ and $F={}^tpQp$. The coefficients of a formula over $[u]$ are evaluated at the same representative $u$ throughout that formula.
\end{enumerate}
\end{notation}

In the ordered presentation the equation of $X$ is $\operatorname{pf}(M)=0$, where
\begin{equation}\label{pf}
 M(x',x'')=
 \begin{pmatrix}A(p)&Q+A(x'')\\-Q+A(x'')&A(r)\end{pmatrix}.
\end{equation}
With the plane, the coordinates and the order of the blocks fixed, the coefficients in \eqref{pf} form an affine space $\mathbb A^{36}$. Each of $p,r$ contributes nine coefficients, and the six independent entries of $Q$ contribute eighteen. On the open subset where the Pfaffian defines a smooth cubic, sending the coefficients to its moduli point gives a dominant map to $\mathcal C_{2,3}$. Indeed, a general cubic in this locus admits a Pfaffian presentation whose restriction to $P$ is the plane of constant rank four in \cite[\S4, Example~2]{ManivelMezzetti05}, and the alternating part of the off-diagonal block can be absorbed in the coordinates $x''$. Conversely, a smooth Pfaffian cubic arising from this plane of matrices belongs to $\mathcal D_2$ by \cite[Propositions~3.5, 3.7(b), \S3.8 and Lemma~3.9]{GalluzzivanGeemen26}.

For the geometric constructions we take the coefficients in the dense open subset where $X$ and its discriminant sextic are smooth, the linear map $u\longmapsto p(u)$ is invertible, $\{F=0\}$ is a smooth cubic sharing no component with $\{D=0\}$, and $Q(u)p(u)$ is nonzero for every $[u]$. A general cubic in $\mathcal C_{2,3}$ has a unique plane, so its discriminant is smooth by the good plane criterion \cite[\S1]{ABBVA14}, and the associated Verra fourfold is smooth by \cite[Theorem~3.12]{GalluzzivanGeemen26}. The remaining open conditions hold for $p(u)=u$ and $Q(u)=\operatorname{diag}(u_0,u_1,u_2)$, and hence hold simultaneously with the smoothness conditions by irreducibility. For the alternative map in Remark~\ref{psi} we also require the polynomial $F\,{}^trQr-({}^tpQr)^2$ to be nonzero. With the same $p,Q$, this holds, for instance, if $r(1,1,1)={}^t(1,0,0)$. The image of the resulting open subset contains a dense open of $\mathcal C_{2,3}$. For a general $X$ in that image we choose its ordered presentation in the corresponding open subset of the fiber over $[X]$. The further choice of a line or a common isotropic subspace is made in the corresponding family over these coefficients, as specified in Theorem~\ref{surface} and Proposition~\ref{transforms}. When we use the equality $N^2(X)=M_{2,3}$ for the marked lattice, we take $[X]$ very general in $\mathcal C_{2,3}$.

For $[u]\in\mathbb P^2_u$ let $\Lambda_u$ be the span of $P$ and $[u:0]$. After choosing $u$, its points have coordinates $[\tau u:x'']$, with $[x'':\tau]\in\mathbb P^3$, and the equation of $P$ in $\Lambda_u$ is $\tau=0$. The cubic section of $\Lambda_u$ contains $P$, and removing this component leaves a quadric surface. These quadrics are the fibers of the projection $\pi_P\colon B_PX=\operatorname{Bl}_P X\longrightarrow\mathbb P^2_u$. For the associated Verra fourfold the first projection $\pi\colon V_4\longrightarrow\mathbb P^2_u$ has a quadric fiber above the same coordinate $[u]$, since the equation of its branch conic is constructed from the coefficients of \eqref{pf}.

\begin{prop}\label{fibers}
Let $C$ be the smooth discriminant sextic and $S$ the double plane branched along $C$. The homomorphism of \cite[equation~(1)]{GalluzzivanGeemen26} sends the class of the line bundle $\gamma\in\operatorname{Pic}(C)[2]$ encoding the component cover of $C$ to the Brauer class $\bar\gamma\in\operatorname{Br}(S)[2]$ of the first quadric fibration of $V_4$. With the preceding coordinates, the two quadric surfaces have equations
\begin{align}
 q_X(x'',\tau)&={}^t(x'')Qx''-\tau\,{}^tkx''+(D-\kappa)\tau^2=0,\label{qx}\\
 q_V(y,\sigma)&=\sigma^2+{}^tyN_\gamma y=0,\qquad
 N_\gamma=Q^*-\frac{1}{2}(p{}^tr+r{}^tp).\label{qv}
\end{align}
The hyperplane $\tau=0$ cuts out the exceptional conic in the first quadric, while $\sigma=0$ cuts out the ramification conic in the second.
\end{prop}

\begin{proof}
The conic bundle given by the first projection of the branch threefold $V_3$ has a Brauer class on $\mathbb P^2_u\setminus C$. At the generic point of $C$ the ternary form diagonalizes as $\langle a,b,\varpi c\rangle$, where $\varpi$ is a local equation of $C$ and $a,b,c$ are units. Its conic class has residue represented by $-ab$, whose square root separates the two lines of the singular conic. Thus, the residue is precisely the component cover $\gamma$. By \cite[Theorem~3.5 and Remark~3.6]{JMM26}, the homomorphism in the statement sends this residue to the extension to $S$ of the pullback conic class. Over $\mathbb C(S)$, intersecting a line of the chosen ruling with $\{\sigma=0\}$ identifies the conic parametrizing the ruling with the pullback of the branch conic, since through each of its points there passes exactly one line of that ruling. The resulting Brauer class is therefore $\bar\gamma$.

By expanding the Pfaffian in its $3\times3$ blocks one obtains
\[
 \operatorname{pf}\begin{pmatrix}A(p)&L\\-{}^tL&A(r)\end{pmatrix}
       =-\det L+{}^tpLr .
\]
In $\Lambda_u$ the off-diagonal block is $L=\tau Q+A(x'')$ and the two diagonal blocks acquire a factor $\tau$. Since $\operatorname{adj}(A(x''))=x''{}^t(x'')$, we have $\det L=\tau^3D+\tau\,{}^t(x'')Qx''$, and $ {}^tpA(x'')r={}^tkx''$. It follows that $-\operatorname{pf}(M(\tau u,x''))=\tau q_X(x'',\tau)$, as required. The matrix in \eqref{qv} is the matrix of \cite[Theorem~3.12]{GalluzzivanGeemen26} written using the columns $p,r$. Adjoining the covering coordinate with our choice of sign gives $q_V$.
\end{proof}

To compare the two families, we work over the function field $K=\mathbb C(\mathbb P^2_u)$. On the chart $u_0\ne0$, choosing values for $\frac{u_1}{u_0}$ and $\frac{u_2}{u_0}$ selects a direction $[u]$ and hence a quadric in each family. By keeping these ratios as variable, we can describe the change of coordinates on all general fibers by a single formula over $K$. An isomorphism of the two generic quadrics over $K$ then gives a birational map of the fourfolds preserving the projection direction.

\begin{thm}\label{phi}
For any coefficients in the ordered presentation \eqref{pf}, consider the linear transformation
\begin{equation}\label{fiber-map}
 y=p\times x''-\tau Qp,\qquad \sigma={}^tpQx'' .
\end{equation}
It satisfies the polynomial identity $q_V(y,\sigma)=Fq_X(x'',\tau)$ and induces a projective isomorphism between the two quadrics over every $[u]$ with $F(u)\ne0$.

Now let $X$ be a general smooth Pfaffian cubic fourfold in $\mathcal C_{2,3}$, choose a general ordered presentation in the above coefficient family, and let $V_4$ be its associated smooth Verra fourfold with branch matrix $N_\gamma$. We take $F\not\equiv0$, so the fiber identification holds over a dense open subset of the base. For $[x':x'']\in X\setminus P$ evaluate the coefficients at $u=x'$, set $\tau=1$ in \eqref{fiber-map} and denote the resulting entries by $Y,\Sigma$. A birational map $\Phi\colon X\dashlongrightarrow V_4$ is given by
\begin{equation}\label{forward}
 \Phi([x':x''])=[(x_iY_j)_{0\leq i,j\leq2}:\Sigma].
\end{equation}
Conversely, evaluate the coefficients at $u$ for a representative $(u,y,\sigma)$ of a point of $V_4$. The inverse is
\begin{equation}\label{inverse}
 \begin{gathered}
 \tau=-{}^tpy,\qquad Z=p\sigma-(Qp)\times y,\\
 \Phi^{-1}(u,y,\sigma)=[\tau u_0:\tau u_1:\tau u_2:Z_0:Z_1:Z_2].
 \end{gathered}
\end{equation}
These maps are mutually inverse between $\{x'\ne0,\ F(x')\ne0\}\subset X$ and $\{F(u)\ne0,\ {}^tp(u)y\ne0\}\subset V_4$. The inverse also maps the remaining points over $F\ne0$ regularly into $P$.
\end{thm}

\begin{proof}
The equation of the second quadric contains both the adjugate of $Q$ and the linear factor $ {}^tpy$. These terms suggest beginning on the exceptional conic with the line joining $[p]$ to $[x'']$, whose coordinates are $p\times x''$. Indeed the restriction of $Q$ to the span of these two columns gives the identity
\[
 {}^t(p\times x'')Q^*(p\times x'')
    =F\,{}^t(x'')Qx''-({}^tpQx'')^2 .
\]
Thus, when $\tau=0$ and $x''$ belongs to the conic, $ {}^tpy=0$ and the square root required by the cover is supplied by $ {}^tpQx''$. To extend this description to $\tau\ne0$ we add a multiple of $Qp$ to the line coordinates. This introduces no mixed term in the adjugate form, since $Q^*Qp=Dp$ and $p\times x''$ is perpendicular to $p$. With the choice $-\tau Qp$ we obtain $ {}^tpy=-\tau F$ and $ {}^try=-{}^tkx''-\tau\kappa$. Substitution now gives
\[
 q_V\bigl(p\times x''-\tau Qp,{}^tpQx''\bigr)=Fq_X(x'',\tau).
\]
Over $F\ne0$ the transformation carries the whole residual quadric to the required fiber. The triple product identity
$(Qp)\times(p\times x'')=p({}^tpQx'')-Fx''$ shows that substituting \eqref{fiber-map} into \eqref{inverse} returns the column $(Fx'',F\tau)$. Thus, the two four dimensional linear maps are inverse up to a scalar whenever $F\ne0$, and this open set is dense for general coefficients.

Returning to the original coordinates of $X$ gives \eqref{forward}. The entries of $Y$ are quadrics and $\Sigma$ is cubic, so all ten projective coordinates have degree three. In \eqref{inverse} a change $(u,y,\sigma)\longmapsto(\lambda u,\mu y,\lambda\mu\sigma)$ multiplies the six entries by $\lambda^2\mu$, as required. The final passage $[Z:\tau]\longmapsto[\tau u:Z]$ is the blow down above $[u]$. It explains why the conic $ {}^tpy=0$ is mapped into $P$ and gives the indicated isomorphism of open subsets.
\end{proof}

\begin{rmk}
For $(i,j,k)$ a cyclic permutation of $(0,1,2)$, the forward and inverse triples have entries
\[
 Y_i=p_jx_{k+3}-p_kx_{j+3}-(Qp)_i,\qquad
 Z_i=p_i\sigma-(Qp)_jy_k+(Qp)_ky_j .
\]
In particular, the formulas can also be read directly in the ten coordinates $[(z_{ij}):s]$ of $\mathbb P^9$. On $z_{ab}\ne0$ one uses $u={}^t(z_{0b},z_{1b},z_{2b})$, $y={}^t(z_{a0},z_{a1},z_{a2})$ and $\sigma=z_{ab}s$ in \eqref{inverse}. The condition $F\ne0$ singles out fibers on which the linear transformation is invertible. At a point above $F=0$ any nonzero coordinate tuple still defines a regular map. On the cubic the whole plane $P$ is in the indeterminacy locus, since the normal directions over any of its points form a line of different projection directions and the morphism $\pi$ would have to assign them a single value if $\Phi$ extended there.
\end{rmk}

\begin{ex}\label{fermat}
The Fermat cubic illustrates what can happen to the target when the Pfaffian data are specialized. Write its equation as $\sum_{i=0}^2(a_i^3+b_i^3)=0$ and choose the plane $P$ given by $a_i+b_i=0$ for all $i$. In the coordinates
\[
 u_i=a_i+b_i,\qquad z_i=\frac{\sqrt{-1}}{2\sqrt{2}}(a_i-b_i)
\]
we have $x'=u$ and $x''=z$. Expanding the sum of each pair of cubes gives the equation $\sum_i u_i z_i^2-\frac{1}{24}\sum_i u_i^3=0$. To obtain a Pfaffian presentation in these coordinates, put
\[
 Q=\operatorname{diag}(u_0,u_1,u_2),\quad
 p_i=3u_i-2(u_0+u_1+u_2),\quad r=\frac{1}{24}p .
\]
Indeed, $k=0$ and a direct expansion gives $F=\sum_i u_i p_i^2=\sum_i u_i^3+24u_0u_1u_2$, so that $D-\kappa=-\frac{1}{24}\sum_i u_i^3$. The residual quadratic form therefore gives precisely the Fermat equation when $\tau=1$.

Writing $g={}^t(u_0p_0,u_1p_1,u_2p_2)$, we obtain the two maps over $F\ne0$ by the formulas
\[
 \begin{aligned}
 [u:z]&\longmapsto (u,\,p\times z-g,\,{}^tgz),\\
 (u,y,\sigma)&\longmapsto [ -({}^tpy)u : p\sigma-g\times y].
 \end{aligned}
\]
The closure of the image is the double cover with equation
\[
 \sigma^2+u_1u_2y_0^2+u_0u_2y_1^2+u_0u_1y_2^2
                 -\frac{1}{24}({}^tpy)^2=0.
\]
At $([0:1:-1],[0:1:1],0)$ this equation and all its first derivatives vanish, so the resulting double cover is singular.

In fact the discriminant of this plane projection excludes every smooth Verra fourfold with the same generic quadric. The matrix of the residual quadratic form is diagonal with entries $u_0,u_1,u_2,-\frac{1}{24}\sum_i u_i^3$, so its discriminant consists of the three coordinate lines and the smooth Fermat plane cubic. An isomorphism of generic quadrics preserves the discriminant up to a square. Multiplication by a square changes every divisorial valuation by an even integer, so each of these four curves must occur with positive odd multiplicity in any effective sextic representing the same class. Their degrees already sum to six, forcing each to occur once and exhausting the divisor. Suppose that this reduced sextic were the determinant of a symmetric matrix $N$ of quadrics defining a smooth branch threefold. At each node we must have $\operatorname{rank}N\leq1$, since at a matrix of rank two the vanishing of the differential of the determinant makes the branch threefold singular at the kernel point. Each coordinate line contains five distinct nodes, so all the quartic entries of $\operatorname{adj}(N)$ vanish identically along it. The differential of $\det N$ would then vanish along the whole line, contrary to its multiplicity one. Every plane in the Fermat cubic is equivalent to $P$ under coordinate permutations and multiplications by cube roots of unity \cite[\S2.5]{DIO23}, so the same obstruction applies to each choice of plane.
\end{ex}

\begin{rmk}\label{two-planes}
Let us compare $\Phi$ with the map constructed by Galluzzi and van Geemen for a general $X\in\mathcal C_{2,2}$ \cite[Theorem~2.4]{GalluzzivanGeemen26}. In their coordinates the two planes $P=\{x_0=x_1=x_2=0\}$ and $P'=\{x_0=x_3=x_4=0\}$ meet at $[0:0:0:0:0:1]$, and projecting from them gives the map
\[
 [x_0:\cdots:x_5]\longmapsto
 \bigl([x_0:x_1:x_2],[x_0:x_3:x_4]\bigr).
\]
For a general direction $[u]$ the intersection $\Lambda_u\cap P'$ consists of the single point $P\cap P'$. Projecting the residual quadric in $\Lambda_u$ from this fixed point therefore gives the second plane coordinate.

For a general $X\in\mathcal C_{2,3}$ the first coordinate of $\Phi$ is again the direction of projection from $P$. To read the second coordinate, fix $[u]$ with $F(u)\ne0$. By \eqref{fiber-map} its three linear forms are the entries of $y=p\times x''-\tau Qp$. Their common zero in $\Lambda_u$ is $[x'':\tau]=[p(u):0]$, since $ {}^tpy=-\tau F$ and $p\times x''=0$ precisely when $x''$ is proportional to $p$. This point of $P$ lies outside the residual quadric, as $q_X(p,0)=F(u)$. Thus, the Pfaffian presentation supplies a center of projection which varies with $[u]$. In both constructions a general line through the center meets the residual quadric in the two points above a general point of the product of planes. The map to the product of planes thus has degree two, and in each case it lifts to a birational map to the associated Verra fourfold. The covering involution exchanges the two points, which in the coordinates of $\Phi$ amounts to changing the sign of $\sigma$ while keeping $u$ and $y$ fixed.
\end{rmk}

\begin{rmk}\label{psi}
For a general projection direction $[u]$, the ordered Pfaffian presentation determines two points $[p(u)]$ and $[r(u)]$ in $P$. The line joining these points gives a second birational map from $X$ to $V_4$, as follows. Set $F_r={}^trQr$, $\Delta=FF_r-\kappa^2$, $v=Fr-\kappa p$, $w=Q^*k=(Qp)\times(Qr)$ and $m=Qv$. When $D F\Delta\ne0$, $[w]$ is the pole of this line with respect to the exceptional conic. The reflection $\rho_w(x'')=x''-2\displaystyle\frac{{}^tkx''}{\Delta}w$ interchanges the two intersections of a general line through $[w]$ with the conic. Indeed $Qw=Dk$ and $ {}^tkw=\Delta$, by the identity for the determinant of the restriction of $Q$ to $\langle p,r\rangle$. Changing $\tau$ to $-\tau$ at the same time preserves \eqref{qx}, since the reflection changes the sign of $ {}^tkx''$. In this way we obtain a fiberwise involution $j(x'',\tau)=(\rho_w(x''),-\tau)$ and a second map $\Psi=\Phi\circ j$.

For $x\in X\setminus P$ evaluate the coefficients at $u=x'$ as before. The map to $\mathbb P^9$ and its inverse in $\mathbb P^5$ are given by
\begin{align*}
 Y_i &=m_i\sum_{a=0}^2 k_a x_{a+3}
           +k_i\sum_{a=0}^2m_a x_{a+3}+\Delta(Qp)_i,
 &\quad \Sigma&=\Delta\sum_{a=0}^2(Qp)_a x_{a+3},\\
 Z_i &=v_i\sum_{a=0}^2 w_a y_a+w_i\sum_{a=0}^2v_a y_a
             +\Delta\sigma p_i,
 & \tau&=\Delta\sum_{a=0}^2p_a y_a .
\end{align*}
Here $i=0,1,2$ and the coefficients in the second line are evaluated at the first coordinate $u$ of the point of $V_4$. More precisely,
\[
 \Psi([x':x''])=[(x_iY_j)_{i,j=0}^2:\Sigma],\qquad
 \Psi^{-1}(u,y,\sigma)=[\tau u_0:\tau u_1:\tau u_2:Z_0:Z_1:Z_2].
\]
To obtain the first line, use $p\times w=-m$ and
$\Delta(p\times x'')=k({}^tmx'')-m({}^tkx'')$ in the composite $\Phi\circ j$ and multiply the fiber coordinates by $\Delta$. To check the inverse, restore the factor $\tau$ in the summand $\Delta\tau Qp$ of the forward fiber map. Pairing $Y$ with $p,v,w$ gives respectively $F\Delta\tau$, $F\Delta\,{}^tkx''$ and $\Delta\,{}^tmx''$. Since $p,v,w$ pair diagonally with $Qp,m,k$, with diagonal entries $F,F\Delta,\Delta$, the second line recovers $F\Delta^2(x'',\tau)$. In particular, these projectivities are inverse over $F\Delta\ne0$, including the fibers there with $D=0$. The forward coordinates have degree nine and the inverse coordinates have bidegree $(8,1)$. On the exceptional conic over a general direction $[u]$, the inverse fiber map of $\Psi$ is obtained by applying the reflection $\rho_w$ to the point recovered by $\Phi^{-1}$. In the next section, we use the cubic map $\Phi$ to associate two rational surfaces in $V_4$
with a general line in $P$.
\end{rmk}

\section{Two families of rational surfaces in the associated Verra fourfold}\label{surfaces}

We keep the ordered Pfaffian presentation and choose a general line $\ell$ in $P$. For a general direction $[u]$, the exceptional conic $C_u=\{[s]\in P\mid{}^tsQ(u)s=0\}$ meets $\ell$ in two points. We consider the incidence surface of all such pairs,
\[
 \bigl\{([u],[s])\in\mathbb P^2_u\times\ell\mid {}^tsQ(u)s=0\bigr\}.
\]
Its first projection has both points of $\ell\cap C_u$ over a general $[u]$. For each pair the point $[s:0]$ belong to the residual quadric. Applying the transformation of Theorem~\ref{phi} and then the covering involution gives two rational maps from the same incidence surface to $V_4$, with respective values
\begin{equation}\label{lifts}
 \bigl(u,\ p(u)\times s,\ \pm{}^tp(u)Q(u)s\bigr).
\end{equation}
The second plane coordinate represents the line joining $[p(u)]$ to $[s]$. By keeping this line and changing the sign of the last coordinate we pass to the other point above the same point of the product. We denote the closures of the images of these two maps by $R_+$ and $R_-$ in the order of the signs in \eqref{lifts}. This choice will determine which surface recovers the original line $\ell$.

\begin{thm}\label{surface}
For general Pfaffian data and a general line $\ell\subset P$, the surfaces $R_+$ and $R_-$ are smooth and are exchanged by the covering involution. Each is the blowup of the second plane at four points in general position. In its span $\mathbb P^8$ each is embedded by the complete system of quartics with a double point at one of the four points and a simple point at the other three. In particular, it has degree nine and sectional genus two. Its projections to the first and second planes have degrees two and one, respectively.
\end{thm}

\begin{proof}
Let $\lambda$ be a column defining $\ell$, and let $o_0=[\lambda]$ be its point in the dual plane. For $[y]\ne o_0$, the line $L_y=\{{}^tys=0\}$ meets $\ell$ in the point represented by $s(y)=\lambda\times y$. We write $p(u)=\mathsf{P} u$ and $Q(u)=\sum_{i=0}^2u_iQ_i$, where $\mathsf{P}$ is invertible for general data. Put $a(y)={}^t\mathsf{P} y$ and $b(s)={}^t({}^tsQ_0s,{}^tsQ_1s,{}^tsQ_2s)$. Then, the conditions that $L_y$ contain $[p(u)]$ and that $C_u$ contain $[s(y)]$ are
\begin{equation}\label{incidences}
 {}^ta(y)u=0,\qquad {}^tb(s(y))u=0 .
\end{equation}
For a general $[y]$, these are independent linear equations in $u$, so the common image of the two surfaces in the product is the closure $G$ of the graph of the map
\begin{equation}\label{net}
 [y]\longmapsto[c(y)],\qquad c(y)=a(y)\times b(s(y)).
\end{equation}
Thus, we can recover the first plane coordinate from three cubics in the second. In the other direction, each of the two intersections of $\ell$ with a general $C_u$ gives one line through $[p(u)]$.

To find the base points of these cubics, consider $d\colon\ell\longrightarrow\mathbb P^2_y$ given by $d([s])=[({}^t\mathsf{P})^{-1}b(s)]$. The restrictions of the three $Q_i$ to $\ell$ are general binary quadratics, so $d$ embeds $\ell$ as a conic. For general data this conic avoids $o_0$, and $ {}^ts\,({}^t\mathsf{P})^{-1}b(s)=0$ has three simple roots. Indeed, for $\mathsf{P}=I_3$, $\lambda={}^t(0,0,1)$ and $b({}^t(v,w,0))={}^t(v^2,w^2,vw)$ the equation is $v^3+w^3=0$ and both the conditions hold. Away from $o_0$, a base point has $[y]=d([s(y)])$. The three roots therefore give precisely three further base points $o_1,o_2,o_3$. They belong to a smooth conic and determine distinct directions through $o_0$, so no three of the four points are collinear.

Near each $o_i$, $i>0$, we may take the direction $s$ of the pencil through $o_0$ and a coordinate along its member as parameters. The condition $[y]=d([s])$ prescribes the latter coordinate, while membership of $d([s])$ in that member cuts out the simple root above. Hence, the minors defining $c$ generate the maximal ideal at $o_i$. At $o_0$ their initial forms are the entries of $a(\lambda)\times b(s)$, binary quadratics with no common zero since $o_0\notin d(\ell)$. Blowing up the four points therefore resolves \eqref{net}. On the resulting surface $B$, let $L$ denote the pullback of a line in the second plane and $E_i$ the exceptional curves. The two projections pull back the line classes to
\begin{equation}\label{systems}
 L_u=3L-2E_0-E_1-E_2-E_3,\qquad L.
\end{equation}
The graph morphism $\nu\colon B\longrightarrow G$ maps the exceptional curve above each simple base point to a line, while $E_0$ maps with degree two to the line $ {}^ta(\lambda)u=0$, as its coordinates are a pencil of quadratics without common zeros. Since the second projection is the blow down from $B$ to the second plane, any curve contracted by $\nu$ would be one of these curves. The first projection is nonconstant on each of them. Thus, $\nu$ is proper and quasi-finite, hence finite, and its birationality identifies $B$ with the normalization of $G$. Over a general point of the image of $E_0$ the normalization separates two points, so $G$ is nonnormal along this line. In particular, the Segre coordinates identify those two points of $B$. To obtain the embeddings with images $R_+$ and $R_-$, we shall see that either choice of the covering coordinate gives the one section missing from the Segre system. Moreover $G$ is the complete intersection \eqref{incidences}. Indeed, the fiber over each base point is a line, while elsewhere these equations cut out a reduced graph. Their complete intersection is pure of dimension two and generically reduced, so it is reduced.

On the open set where $u=c(y)\ne0$ and $ {}^t\lambda p(u)\ne0$, the identity $p(u)\times(\lambda\times y)=-({}^t\lambda p(u))y$ gives the two lifts in the coordinates of the second plane,
\begin{equation}\label{explicit-lifts}
 [y]\longmapsto\left(u,\ y,\ \mp
 \frac{{}^tp(u)Q(u)(\lambda\times y)}{{}^t\lambda p(u)}\right).
\end{equation}
They are distinct at a general point, since $[p(u)]$ avoids the tangents to $C_u$ at its two intersections with $\ell$. The last coordinate of either lift is a rational section of $\nu^*\mathcal O(1,1)$ whose square is the pullback of the negative branch polynomial. This square is regular in each local trivialization, so the section extends to $B$ by normality. We have thus obtained two morphisms to $V_4$.

The hyperplane class in either morphism pulls back to
\begin{equation}\label{polarization}
 \mathcal H=L_u+L=4L-2E_0-E_1-E_2-E_3=-K_B+(L-E_0).
\end{equation}
Since $B$ is a del Pezzo surface of degree five, $-K_B$ is very ample \cite[Chapter~8]{Dolgachev12}, and adding the base point free pencil $L-E_0$ preserves very ampleness. We have $\mathcal H^2=9$ and $K_B\mathcal H=-7$, so Kodaira vanishing and Riemann--Roch give $h^0(B,\mathcal H)=9$. The nine Segre coordinates span eight sections, since the Koszul resolution of the complete intersection \eqref{incidences} gives just one bilinear equation up to a scalar. To see that the covering coordinate supplies the ninth, consider $E_0$ above the line $ {}^ta(\lambda)u=0$. The pencil of binary quadratics $ {}^tsQ(u)s$ on $\ell$ gives its map of degree two to this line, the two points over a general $u$ being the roots of the quadratic. On the line the square of the covering coordinate is $-{}^t\lambda Q^*(u)\lambda$. In coordinates $\lambda={}^t(0,0,1)$ this is the negative determinant of the upper left block of $Q(u)$, hence the discriminant of the pencil up to a nonzero scalar. The double cover $E_0\simeq\mathbb P^1\longrightarrow\mathbb P^1$ has two distinct branch values, so this quadratic cannot be the square of a linear form on the line. Every bilinear section restricts to the pullback of such a linear form. Thus each morphism uses all nine sections and embeds $B$ in $\mathbb P^8$. Adjunction now gives sectional genus $1+\frac{9-7}{2}=2$.
\end{proof}

The same polarized blowup occurs in the Gushel--Mukai fourfolds of discriminant $20$ studied by Hoff and Staglianò \cite[Lemma~3.1]{HoffStaglianò20}, and also as the smooth surface from which Russo and Staglianò project in an example in their locus $\mathcal S_{53}\subset\mathcal C_8$ \cite[\S3 and Table~1, example~13]{RussoStaglianò26}. Indeed, four ordered points in general position in a plane form a projective frame, and the complete system \eqref{polarization} identifies the three polarized models.

\begin{cor}\label{rational}
The second projection of $V_4$ admits a rational section, and $V_4$ is rational.
\end{cor}
\begin{proof}
We can check the existence of a section directly in the branch equation. Put $u=c(y)$, $s=\lambda\times y$ and $\beta={}^t\lambda p(u)$. Then, ${}^tpy={}^tsQs=0$ by \eqref{incidences} and $p\times s=-\beta y$. Taking the determinant of $Q$ on the span of $p,s$ gives
\[
 \beta^2\,{}^tyN_\gamma y
 ={}^t(p\times s)Q^*(p\times s)
 =F\,{}^tsQs-({}^tpQs)^2=-({}^tpQs)^2.
\]
Thus, either choice of sign for $\displaystyle\frac{{}^tpQs}{\beta}$ supplies a point of the generic quadric over $\mathbb C(\mathbb P^2_y)$. By projecting this smooth quadric from that point we obtain a birational map to a plane over the same field, whose inverse takes a line through the point to its residual intersection with the quadric. This proves rationality directly from the second projection of $V_4$.
\end{proof}

For a very general $X\in\mathcal C_{2,3}$, the residual quadric class $h^2-[P]$ has intersection numbers $2,-2,-2$ with the basis $h^2,[P],t$ of $N^2(X)$. Since a rational section would give a class with intersection number one, the projection from $P$ has no rational section \cite[proof of Proposition~2]{ABBVA14}. By Theorem~\ref{phi}, the same holds for the first projection of $V_4$. For the second projection, Singh proves the existence of a rational section for odd $n$ under the hypotheses of \cite[Proposition~3.7]{Singh26}. In the case $n=3$, varying the line $\ell$ in $P$ gives two explicit families of such sections through the surfaces $R_+(\ell)$ and $R_-(\ell)$.

\begin{prop}\label{inverse-surfaces}
The restriction of the inverse rational map $\Phi^{-1}$ to $R_+$ has image dense in $\ell$, and its restriction to $R_-$ is dominant onto $P$ with degree three.
\end{prop}
\begin{proof}
Substituting the lifts in the inverse fiber coordinates produces $\tau=0$ and, up to a scalar, also the following two points in the plane $P$,
\begin{equation}\label{chord}
 \begin{aligned}
 \Phi^{-1}\bigl(u,p\times s,\ {}^tpQs\bigr)&=[0:s],\\
 \Phi^{-1}\bigl(u,p\times s,-{}^tpQs\bigr)&=[0:\rho_p(s)],
 &\rho_p(s)&=s-2\frac{{}^tpQs}{F}\,p .
 \end{aligned}
\end{equation}
Indeed $(Qp)\times(p\times s)=p({}^tpQs)-Fs$. For $F\ne0$, the two points in \eqref{chord} are the intersections of the line through $[p]$ and $[s]$ with $C_u$, as one sees by solving the quadratic equation of the conic on that line. For a general $[s]\in\ell$ the condition $ {}^tsQ(u)s=0$ cuts out a line of possible directions $[u]$, proving the assertion about $R_+$.

For a general $[z]\in P$, the directions for which $z$ belongs to $C_u$ likewise form the line $L_z=\{[u]\mid{}^tzQ(u)z=0\}$. Since $\rho_p$ is an involution, the marked point that could map to $[z]$ on the negative sheet is represented on $L_z$ by the cubic column
\[
 S_z(u)=F(u)z-2({}^tp(u)Q(u)z)p(u).
\]
Its entries have no common zero on $L_z$ for general $z$. Where $F\ne0$ this follows from invertibility of the reflection. Where $F=0$ and $D\ne0$, the point $[p(u)]$ belongs to the smooth conic $C_u$, and a common zero would put $[z]$ on both the conic and its tangent at $[p(u)]$, forcing $[z]=[p(u)]$. We can avoid the curve traced by these latter points and the conics corresponding to $F=D=0$. There are only finitely many such directions for general data, since having no common component is open and is realized by $p(u)=u$, $Q(u)=\operatorname{diag}(u_0,u_1,u_2)$. The three cubics consequently define a morphism from $L_z$ to $P$ whose pullback of $\mathcal O_P(1)$ is $\mathcal O_{L_z}(3)$. The pullbacks of lines form a base point free linear system on the smooth curve $L_z$. By Bertini's theorem in characteristic zero a general member is reduced, hence consists of three distinct points.

For general $z$ the line $L_z$ meets $\{FD=0\}$ in finitely many points. We choose $\ell$ to avoid their images under the morphism and the point $[z]$ itself. At each of the three remaining parameters $u$ the conic is smooth and $\rho_p$ is an involution. The point $[s]=[S_z(u)]$ is then the unique point of $C_u\cap\ell$ with $\rho_p([s])=[z]$. Since $F(u)\ne0$, the point $[p(u)]$ lies outside $C_u$, and \eqref{lifts} defines the negative lift of $(u,[s])$. The three lifts are distinct because their first coordinates are distinct. These open conditions hold for a general pair $(z,\ell)$. For a fixed general $\ell$ the complement of the parametrized open set in $R_-$ has dimension at most one, so its image under $\Phi^{-1}$ cannot contain a general $[z]\in P$. This proves the degree assertion.
\end{proof}

\begin{cor}\label{surface-classes}
Let $h_1,h_2$ be the pullbacks of the hyperplane classes from the two plane factors in their given order. For $R=R_+$ or $R_-$ one has
\[
 h_1^2[R]=2,\qquad h_1h_2[R]=3,\qquad h_2^2[R]=1,\qquad [R]^2=11.
\]
Moreover $[R_+]+[R_-]=(h_1+h_2)(h_1+2h_2)$.
\end{cor}
\begin{proof}
The first three numbers are $L_u^2,L_uL,L^2$ by \eqref{systems}. The tangent sequences for the hypersurface $V_4$ in the total space of $\mathcal O(1,1)$ give
$c(TV_4)=(1+h_1)^3(1+h_2)^3\frac{1+h_1+h_2}{1+2(h_1+h_2)}$,
so $\int_R c_2(TV_4)=2\cdot2+7\cdot3+2\cdot1=27$. Using $c_1(TV_4)|_R=2\mathcal H$, $\int_R c_2(TR)=7$ and $K_R^2=5$, the normal sequence gives $[R]^2=27-7+2K_R\mathcal H+K_R^2=11$. Finally the inverse image of the complete intersection \eqref{incidences} consists of the two lifts, each of multiplicity one at its generic point, giving the stated sum.
\end{proof}

\begin{rmk}\label{families-of-surfaces}
Having fixed a general ordered Pfaffian presentation, we may regard the line $\ell$ in \eqref{lifts} as a parameter in $P^\vee$. Keeping this parameter in the two maps and taking the reduced closures of their images in $P^\vee\times V_4$, we obtain two families whose generic fibers are geometrically integral surfaces by Theorem~\ref{surface}. By generic flatness and openness of geometric integrality, both families are flat with integral surface fibers over a common dense open subset $U\subset P^\vee$. For each $\ell\in U$, the fiber of either family contains the corresponding surface $R_\pm(\ell)$ and therefore coincides with it.

By Proposition~\ref{inverse-surfaces}, the closure of the image of $R_+(\ell)$ under $\Phi^{-1}$ recovers $\ell$. Thus, distinct lines give distinct surfaces in the first family, and applying the covering involution gives the same conclusion for the second. Each family therefore depends on two parameters.

The two families also have distinct numerical classes. Indeed, for a fixed $\ell\in U$, Corollary~\ref{surface-classes} gives
\[
 [R_+]\cdot[R_-]
 = [R_+]\cdot(h_1+h_2)(h_1+2h_2)-[R_+]^2
 = 2+3\cdot3+2\cdot1-11=2.
\]
Since $[R_+]^2=11$ and the numerical class is constant in each flat family over $U$, no member of one family is numerically equivalent to a member of the other.

For a fixed line $\ell\in U$ represented by $[\lambda]\in P^\vee$, the surfaces $R_+(\ell)$ and $R_-(\ell)$ share a smooth conic. Indeed, under either embedding in the proof of Theorem~\ref{surface}, the image of $E_0$ is the full inverse image in $V_4$ of the line $\{[u]\mid {}^t\lambda p(u)=0\}\times\{[\lambda]\}$. Thus, the number $2$ above is the degree of the intersection product even though the two surfaces meet along a curve.
\end{rmk}

\section{Surfaces in the cubic fourfold and their transforms}\label{surfaces-X}

Throughout this section we take $X$ very general in $\mathcal C_{2,3}$, with general Pfaffian data in \eqref{pf}, so that $h^2,[P],t$ generate its integral algebraic lattice, as in Definition~\ref{cubic-def}. We begin with a linear surface section, a quartic scroll and a quintic del Pezzo surface in $X$. In Proposition~\ref{transforms}, we determine their classes and describe how their strict transforms in $V_4$ project to the first plane. To understand what happens to the class of the plane $P$ itself, along which $\Phi$ is undefined, we examine the two quadric fibrations over the plane cubic $D_F=\{F=0\}$. Along this curve the two linear maps on the fibers drop to rank two. Their projectivized kernels give a ruled surface in each fibration, and blowing up these surfaces gives the common resolution of Proposition~\ref{resolution}. The blow down from $\operatorname{Bl}_P X$ to $X$ embeds the ruled surface on the cubic fourfold side as a smooth elliptic ruled surface $\mathcal Z$ of degree six. Using this resolution, together with the classes computed in Proposition~\ref{transforms}, we determine in Proposition~\ref{graph} how the graph of $\Phi$ acts on algebraic classes and compare this action with the strict transforms of the surfaces considered above.

\begin{notation}
For a general $3$-space $L\subset\mathbb P^5$ we put $S_L=X\cap L$. Let $I\subset\mathbb C^6$ be a general two dimensional subspace isotropic for every $M(x)$, and let $J\subset\mathbb C^6$ be a general hyperplane. We use the Pfaffian surfaces
\[
 T=\{x\in X\mid I\cap\ker M(x)\ne 0\},\qquad
 Y=\{x\in X\mid\ker M(x)\subset J\}.
\]
The classical Pfaffian construction gives a quartic scroll $T$ and an anticanonically embedded quintic del Pezzo surface $Y$ \cite[\S1.6]{Hassett16}, \cite[Proposition~3.7]{GalluzzivanGeemen26}. In the proof below we check that a general common isotropic $I$ for our presentaton gives a smooth rational normal scroll. Their strict transforms, and that of $S_L$, will be denoted by $T',Y',S'_L$. Each is the closure in $V_4$ of the image of the surface in the common open set of Theorem~\ref{phi}.
\end{notation}

\begin{prop}\label{transforms}
The surfaces $S'_L,T',Y'$ are rational and their projections to the first plane have degrees $2,2,4$, respectively. The normalizations of the first plane in the function fields of $S'_L$ and $T'$ are double covers whose branch divisors have degrees four and two. In $N^2(X)$ one has
\[
 [S_L]=h^2,\qquad [T]=h^2+[P]-t,\qquad [Y]=2h^2-[P]+t .
\]
In particular, $h^2,[P],[T]$ is a basis represented by surfaces in $X$.
\end{prop}

\begin{proof}
The smoothness of $X$ implies that $M(x)$ has rank four throughout $X$, since all first derivatives of the Pfaffian vanish at matrices of rank at most two. At $x=[0:z]\in P$ its kernel is spanned by $(z,0)$ and $(0,z)$. Requiring both vectors to lie in $J$ imposes two independent linear equations on $z$, and hence $Y$ meets $P$ in one reduced point.

To see why the scroll is smooth for the chosen presentation, let $G_M\subset\operatorname{Gr}(2,6)$ be the common isotropic locus. The six coefficient forms of $M$ are independent, since a nonzero $x$ with $M(x)=0$ would give a singular point of $X$. Thus, $G_M$ is a section by six Pl\"ucker hyperplanes, which is nonempty of dimension at least two by the projective dimension theorem. A dependence among their differentials at $I\in G_M$ would give $[x]\in\mathbb P^5$ with $I\subset\ker M(x)$. Indeed, the tangent space to the Grassmannian is $\operatorname{Hom}(I,\mathbb C^6/I)$, and differentiating the restriction of an alternating form to $I$ pairs each vector of $I$ with all vectors of $\mathbb C^6$. Such an $x$ would belong to $X$ and have $\ker M(x)=I$. At a form of rank four the differential of the Pfaffian is, up to a nonzero scalar, restriction of the varying form to $\bigwedge^2\ker M(x)$, as one sees in a basis adapted to the kernel. All six forms vanish on $\bigwedge^2 I$, contradicting the smoothness of $X$. It follows that $G_M$ is a smooth surface, with trivial canonical bundle by adjunction. Every Pl\"ucker line in this surface has normal bundle $\mathcal O_{\mathbb P^1}(-2)$ and hence is isolated in the projective scheme of lines. There are therefore finitely many such lines.

Choose $I$ away from these lines: for every $[v]\in\mathbb P(I)$ the linear map $x\longmapsto M(x)(v,-)$ from the space of $x$ coordinates to $(\mathbb C^6/I)^\vee$ is surjective. Otherwise some $w\notin I$ would pair to zero with $v$ under every $M(x)$, and the planes containing $v$ in $I+\langle w\rangle$ would form a line in $G_M$ through $I$. As $[v]$ varies, the kernels consequently form a bundle $\mathcal E$ on $\mathbb P(I)$ fitting into
\[
 0\longrightarrow\mathcal E\longrightarrow\mathcal O^{\oplus6}
 \longrightarrow\mathcal O(1)^{\oplus4}\longrightarrow0.
\]
The projective bundle of lines in $\mathcal E$ parametrizes the pairs $([v],[x])$ with $M(x)v=0$. Its image in $\mathbb P^5$ is the rank at most one locus of the $4\times2$ matrix $M(x)|_I\colon I\longrightarrow(\mathbb C^6/I)^\vee$. We have excluded rank zero, so its kernel recovers $[v]$ by a morphism and the image is isomorphic to $\mathbb P(\mathcal E)$. The hyperplane bundle pulls back to the dual tautological line bundle, with self intersection $-\deg\mathcal E=4$. Dualizing the sequence shows that its six sections are supplied by the six coordinates of $\mathbb P^5$. Thus, the image is the smooth rational normal quartic scroll $T$.

To see the intersection with the scroll, write a basis of $I$ as $(a,b),(c,d)$. Isotropy for the matrices parametrized by $P$ gives $a\times d+b\times c=0$, so the four columns belong to a common subspace $B\subset\mathbb C^3$ of dimension at most two. For general $I$ this dimension is two. The condition defining $P\cap T$ amounts to intersecting the line $\mathbb P(I)$ with the quadric $\{[(\lambda z,\mu z)]\}\simeq\mathbb P^1\times\mathbb P(B)$ in $\mathbb P(B\oplus B)$ and retaining $[z]$ from each intersection. 

For fixed $B$ the spaces $I\subset B\oplus B$ isotropic for the plane of matrices form the Lagrangian Grassmannian of a single nondegenerate alternating form on $B\oplus B$. This is an irreducible threefold. For example, the line spanned by $(b_1,b_1),(b_2,-b_2)$ for a basis $b_1,b_2$ of $B$ meets the quadric in two simple points with distinct $[z]$, so this property holds on a dense open set. Allowing $B$ to vary gives an irreducible five dimensional family, since a general $I$ determines $B$. The incidence variety over the planes $B\subset\mathbb C^3$ with these Lagrangian Grassmannians as fibers is projective and irreducible. Its image is the closure of this family and contains the spaces for which the four columns span only a line. On this closure the allowed coefficient forms define a base point free system of Pl\"ucker hyperplanes, since they span a complement to the three forms parametrized by $P$, and those three already vanish there. The three coefficients of $M(x',0)$ may be chosen independently. Three general hyperplanes from this system cut out a surface, while their intersection with the closed complement of the two simple point condition has dimension at most one. Here the system is the restriction of all Pl\"ucker hyperplanes, so each cut is a hyperplane section in the Pl\"ucker embedding. Thus, a general $I$ for general ordered coefficients satisfies this condition and gives two reduced points of $P\cap T$.

The plane meets $S_L$ in the single point $P\cap L$. On blowing up the simple base points of the hyperplanes through $P$ on each surface, the resulting base point free systems have self intersections $3-1=2$, $4-2=2$, and $5-1=4$. Since these numbers are positive, the corresponding maps dominate the plane with the asserted degrees. Each original surface is rational, and $\Phi$ preserves the projection direction. For the first two surfaces the inverse image of a general line in the base is the strict transform of a smooth hyperplane section, by Bertini's theorem and simplicity of the base points. These curves have genera one and zero, respectively. In the Stein factorization of each projection from the blown-up surface, the finite factor is the normalization of the plane in the function field of the blown-up surface and has degree two. The birational morphism to the normal surface is an isomorphism away from finitely many points of the latter. A general line avoids their images, so the restrictions of the finite factors have exactly the genera just computed. The Riemann--Hurwitz formula yields branch divisors of degrees four and two.

For a smooth surface $G\subset X$ the normal bundle sequence gives
\[
 [G]^2=6\deg G+3(h|_G)K_G+K_G^2-\int_Gc_2(T_G).
\]
The three numbers $(h|_G)K_G,K_G^2,\int_Gc_2(T_G)$ are $-6,8,4$ for the scroll and $-5,5,7$ for the del Pezzo surface, giving $[T]^2=10$ and $[Y]^2=13$. Writing $[G]=a h^2+b[P]+ct$, the intersections with $h^2$ and $[P]$ give $(b,c)=(4-3a,4a-5)$ for $T$ and $(b,c)=(5-3a,4a-7)$ for $Y$. Their self intersections then give $(2a-3)(a-1)=0$ and $(2a-3)(a-2)=0$, respectively. The integral solutions give the stated identities.
\end{proof}

\begin{rmk}
The inverse coordinates give equations for these subvarieties. On the open set $F\,{}^tpy\ne0$ put $\xi=(\tau u,Z)$ as in \eqref{inverse}. Choose linear equations $b_1,b_2$ for $L$ and a basis $e,f$ of $I$. In a basis of $J$, let $M_i(\xi)$ denote the matrix obtained from $M(\xi)|_J$ by deleting its $i$-th row and column. The three strict transforms are the closures in $V_4$ of the respective loci
\[
\begin{array}{ll}
 S'_L:& b_1(\xi)=b_2(\xi)=0,\\
 T':& \operatorname{rank}[M(\xi)e\ \ M(\xi)f]\le1,\\
 Y':& \operatorname{pf}(M_i(\xi))=0\quad(1\le i\le5).
\end{array}
\]
The rank condition singles out the points at which some vector of $I$ belongs to the kernel. The five Pfaffians express the condition that the form restricted to $J$ have rank at most two, which for a form of rank four is equivalent to its kernel being contained in $J$. The plane $P$ itself is disjoint from the common open set. In the blowup, the exceptional conics correspond, over $F\ne0$, to the divisor $ {}^tpy=0$ in $V_4$, which the inverse sends into $P$.
\end{rmk}

\begin{prop}\label{resolution}
Let $D_F=\{F=0\}$ in the first plane. For general Pfaffian data $D_F$ is a smooth cubic. The two fiber maps above $D_F$ have projectivized kernels $K_x\subset\widetilde X=\operatorname{Bl}_P X$ and $K_v\subset V_4$ which are ruled surfaces over $D_F$. Blowing up these surfaces gives a common resolution $W$. The morphism $\widetilde X\longrightarrow X$ embeds $K_x$ as a smooth elliptic ruled surface $\mathcal Z$ of degree six and class $2h^2-t$.
\end{prop}

\begin{proof}
The smoothness of the plane cubic is an open condition on the data, and it holds for $p=u$ and $Q=\operatorname{diag}(u_0,u_1,u_2)$ since then $F=\sum_i u_i^3$. Both linear transformations in Theorem~\ref{phi} have rank two everywhere along $D_F$. Indeed, their product in either order is $F$ times the identity, the block $p\times x''$ has rank two, and the components of $p\sigma-(Qp)\times y$ span at least two independent linear forms if $Qp\ne0$. When $Qp=0$ the two inverse outputs depend independently on $\sigma$ and $ {}^tpy$. Here $p(u)$ is nowhere zero.

The projectivized kernels are smooth ruled surfaces $K_x\subset\widetilde X$ and $K_v\subset V_4$ over $D_F$. They belong to the quadrics because each kernel is the image of the opposite transformation at $F=0$, and the two transformations multiply the corresponding quadratic forms by $F$. Locally the linear map is equivalent to $\operatorname{diag}(1,1,F,F)$. Indeed, after splitting off an invertible minor of order two, the remaining block vanishes on $D_F$ and is divisible by $F$. The identity with the opposite transformation shows that the quotient block is invertible. Near the forward kernel, at least one of the last two fiber coordinates is invertible in an affine chart. The coordinate ideal of the transformation is therefore generated by $F$ and the first two affine fiber coordinates. The quotient by this ideal is the coordinate ring of the projective line kernel over $D_F$ on the chosen chart, and the residual quadric equation vanishes in the quotient. The restricted ideal is thus the ideal sheaf of $K_x$ in $\widetilde X$. The same argument for the inverse gives the ideal sheaf of $K_v$ in $V_4$. In the fiber product of the two ambient projective bundles over $\mathbb P^2_u$, the closure of the graph is the blowup of the ideal of the defining coordinates, by the Rees algebra construction. Exchanging the factors identifies the two graphs over $F\ne0$ and hence their closures. We denote this common blowup by $W$. In the following diagram each arrow is labeled above by its blowup center and below by its exceptional divisor.
\[
\begin{tikzcd}[row sep=0.65cm, column sep=1.2cm]
  & & W
      \arrow[dl, "K_x"', "e"]
      \arrow[dr, "K_v", "e'"']
    & \\
  X
    & \widetilde X \arrow[l, "P"', "E"]
    & & V_4
\end{tikzcd}
\]
We also write $E$ for its pullback to $W$, and we denote the pullbacks of $h,h_1,h_2$ by $H,a,b$. The second plane coordinates $p\times x''-\tau Qp$ have class $H+a$ on $\widetilde X$, with their common exceptional factor removed on $W$. The coordinate $\sigma$ has the same local fiber weight after trivializing the base, and the three resolved $y$ coordinates have no common zero because $V_4$ is finite over the product of planes. Hence, $b=H+a-e$. The generic quadric over $D_F$ is smooth for general coefficients. Indeed, at $r=0$ its determinant is $D^2$, and one can choose $Q,p$ so that $D_F$ is smooth and shares no component with $D=0$. The divisor over $D_F$ is therefore generically reduced and irreducible, since its fibers are quadric surfaces and its generic fiber is smooth. At a general point of $K_x$ the fibration is smooth and $F$ is a local parameter pulled back from the base. Thus, $F$ has order one along $K_x$ and its total transform contains $e$ with multiplicity one. The strict transform of the divisor is contracted into $K_v$, since along $F=0$ the image of the fiber transformation lies in the opposite kernel. As the opposite blowup has the single irreducible exceptional divisor $e'$, this strict transform is $e'$. The total transform of the plane cubic $D_F$ consequently gives $3a=e+e'$.

To identify the image $\mathcal Z$ of $K_x$ in the cubic, we use the convention that projectivization parametrizes lines. The spaces $\Lambda_u$ form the projective bundle over $\mathbb P^2_u$ of $\mathcal O^{\oplus3}\oplus\mathcal O(-1)$. A choice of $u$ writes the last component as $\tau u$, so the morphism to $\mathbb P^5$ sends $[x'':\tau]$ to $[\tau u:x'']$ and pulls the hyperplane bundle back to the dual of the tautological line. Write $L$ for the restriction of $\mathcal O(-1)$ to $D_F$, and $\mathcal K$ for the kernel of the forward fiber map along $D_F$. Then, $K_x=\mathbb P(\mathcal K)$ and projection to the last summand gives an exact sequence on~$D_F$,
\[
 0\longrightarrow L\xrightarrow{\ (p,0)\ }\mathcal K
   \xrightarrow{\ \tau\ } L\longrightarrow0 .
\]
Indeed, at $\tau=0$ the kernel consists precisely of multiples of $(p(u),0)$. Since $p(u)$ is nowhere zero and $\mathcal K$ has rank two, the last arrow is surjective on every fiber. Since $p(u)=\mathsf P u$ with $\mathsf P$ invertible, the section $\tau=0$ maps isomorphically to the plane cubic $p(D_F)$ under the morphism to $X$. Along each ruling the coordinate $\tau u$ has nonzero derivative transverse to $P$. Thus, the morphism is injective with injective differential along the section and is an isomorphism onto its image away from $P$, so it embeds $K_x$ in $X$. If $\xi$ is the first Chern class of the dual tautological line on $K_x$, the projective bundle formula for lines gives $h^2[\mathcal Z]=\deg(\xi^2)=-\deg\mathcal K=-2\deg L=6$, since $D_F$ is a plane cubic. The section $\tau=0$ corresponds to the line subbundle $\ker(\tau)\subset\mathcal K$. By the exact sequence above, both $\ker(\tau)$ and $\mathcal K/\ker(\tau)$ are isomorphic to $L$. Hence, the normal bundle of the section in $K_x$ is isomorphic to $L^\vee\otimes L\simeq\mathcal O_{D_F}$, so its self intersection is zero. This section is precisely the restriction of $E$ to $K_x$ with multiplicity one. Indeed, on a base chart where one coordinate of $u$ is a unit, the pullback of the ideal of $P$ is generated by $\tau$. The excess formula give $-E^2$ for the pullback of $[P]$, because $c_1(N_{P/X})=0$ by the normal sequence for $P\subset X\subset\mathbb P^5$ \cite[\S6.3]{Fulton98}. Restricting to $K_x$ therefore gives $[P]\cdot[\mathcal Z]$ as the negative of the self intersection of this section, which is zero. The projective bundle formula over the elliptic curve gives $h|_{\mathcal Z}\cdot K_{\mathcal Z}=-6$, $K_{\mathcal Z}^2=0$ and $\int_{\mathcal Z}c_2(T_{\mathcal Z})=0$, so the normal bundle calculation in Proposition~\ref{transforms} gives $[\mathcal Z]^2=18$. Writing $[\mathcal Z]=d h^2+(6-3d)[P]+(4d-9)t$, as required by its first two pairings, its square forces $(d-2)(2d-5)=0$. Hence, we obtain $[\mathcal Z]=2h^2-t$.

\end{proof}

\begin{rmk}\label{elliptic-scroll}
The inclusion $\mathcal C_{2,3}\subset\mathcal C_{18}$ \cite[Corollaries~8.14 and~8.16(1)]{YangYu23} has a geometric interpretation in terms of $\Phi$. By Proposition~\ref{resolution}, the primitive sublattice $\langle h^2,t\rangle$ has basis $h^2,[\mathcal Z]$, with intersection matrix
$\bigl(\begin{smallmatrix}3&6\\6&18\end{smallmatrix}\bigr)$ of determinant $18$. Thus, the ruled component of the indeterminacy locus of $\Phi$ gives the second generator of this marking. For the geometry of sextic elliptic ruled surfaces in a general member of $\mathcal C_{18}$, see \cite[Theorem~2]{AHTVA19}.
\end{rmk}

\begin{prop}\label{graph}
Let $\Gamma\subset X\times V_4$ be the closure of the graph of $\Phi$, and let $h_1,h_2$ be the two plane classes. For a very general $X$, the classes $h_1^2,h_1h_2,h_2^2,[R_+]$ form an integral basis of the Hodge lattice of $V_4$. In this basis the action of $\Gamma$ on the effective basis of Proposition~\ref{transforms} is
\[
 \begin{aligned}
 \Gamma_*h^2&=2h_1^2+h_1h_2+[R_+],\\
 \Gamma_*[P]&=h_1^2+h_1h_2-[R_+],\\
 \Gamma_*[T]&=h_1^2+3h_1h_2+h_2^2 .
 \end{aligned}
\]
In the original marking this gives $\Gamma_*t=2h_1^2-h_1h_2-h_2^2$. For general choices, $[S'_L]=\Gamma_*h^2$, $[T']=\Gamma_*[T]$ and $[Y']=5h_1^2-h_2^2+3[R_+]$, whereas $\Gamma_*[P]$ has no effective surface representative.
\end{prop}

\begin{proof}
We use the resolution of Proposition~\ref{resolution}, with exceptional classes $e,e'$ and pullback hyperplane classes $H,a,b$ as in its proof.
To identify the class of $R_+$ in this resolution, intersect the incidence divisor $ {}^tpy=0$ with $ {}^t\lambda Z=0$, where $\lambda$ defines the general line $\ell$ used for $R_+$. Over $F\ne0$ the intersection is the inverse image of $\ell$ in the exceptional conic family, hence is the open part of the projective line bundle over $\ell$ obtained by restricting $E\longrightarrow P$. It therefore gives $R_+$ with multiplicity one. Over $D_F$ the inverse kernel $K_v$ is given by $ {}^tpy=0$ and $p\sigma=(Qp)\times y$. It projects isomorphically onto the divisor $ {}^tpy=0$ in $D_F\times\mathbb P^2_y$, since these equations determine $\sigma$ linearly. On the incidence divisor over $D_F$ both $Qp$ and $y$ are perpendicular to $p$, so their cross product belongs to $\langle p\rangle$. Outside $K_v$ the vector $Z=p\sigma-(Qp)\times y$ is consequently a nonzero multiple of $p$, and $ {}^t\lambda Z=0$ forces $ {}^t\lambda p(u)=0$. Since $p$ is invertible, this cuts $D_F$ in finitely many points. Over each of them the incidence fiber is finite over the line $ {}^tpy=0$ in the second plane, so these fibers contribute no surface. Thus, $R_+$ and $K_v$ are the only surface components. Comparing intersections with $h_1h_2$ now gives multiplicity one for $K_v$, since $h_1h_2[R_+]=h_1h_2[K_v]=3$ and $h_1h_2(h_1+h_2)(2h_1+h_2)=6$. Thus,
\[
 [R_+]=(h_1+h_2)(2h_1+h_2)-[K_v].
\]
Let $i$ be the inclusion of $K_v$ in $V_4$. By adjunction in $D_F\times\mathbb P^2_y$ its canonical class is $i^*(h_1-2h_2)$. Since $c_1(T_{V_4})=2h_1+2h_2$, the first Chern class of its normal bundle is $3i^*h_1$. By the excess formula the class of $K_v$ pulls back to $(3a-e')e'=(3a-e)e$ on $W$, whose pushforward to $X$ is $[\mathcal Z]$.

We can now compute the transpose correspondence $\Gamma^*$ by pulling back to $W$ and pushing forward to $X$. The blowup along $K_x$ sends $e$ to zero and $e^2$ to $-[K_x]$. The equality $a=H-E$ on $\widetilde X$ likewise gives the pushforward $h^2-[P]$ for $a^2$. Using $b=H+a-e$ in the four target classes we obtain
\[
 \begin{aligned}
 \Gamma^*(h_1^2)&=h^2-[P], &\Gamma^*(h_1h_2)&=2h^2-[P],\\
 \Gamma^*(h_2^2)&=4h^2-[P]-[\mathcal Z], &\Gamma^*[R_+]&=12h^2-6[P]-2[\mathcal Z].
 \end{aligned}
\]
To determine the integral span of the four classes, we compare the two sides on $W$. For each blowup in Proposition~\ref{resolution}, the integral blowup formula gives an orthogonal decomposition in degree four into the pullback from the fourfold and a copy of $H^2$ of the center with its intersection form multiplied by $-1$. All classes in the additional summands are algebraic and their groups are torsion free, since the centers are the plane and two projective line bundles over a smooth curve. As $H^4(X,\mathbb Z)$ is torsion free, the two blowups starting from $X$ give torsion-free $H^4(W,\mathbb Z)$, and $H^4(V_4,\mathbb Z)$ is torsion free as a direct summand. Pullback therefore identifies the transcendental lattices of $X$ and $V_4$ integrally and isometrically with the same orthogonal complement of the integral Hodge classes in $H^4(W,\mathbb Z)$. This common lattice has rank $20$ and $b_4(V_4)=24$ \cite[\S\S1.2,~1.7]{GalluzzivanGeemen26}. Hence, the Hodge lattice of $V_4$ has rank four. In the order given in the statement, Corollary~\ref{surface-classes} gives the matrix
\[
 \begin{pmatrix}0&0&2&2\\0&2&0&3\\2&0&0&1\\2&3&1&11\end{pmatrix}.
\]
Its determinant is $-36$. Since the full integral Hodge lattices are primitive in their unimodular middle cohomology lattices, their common transcendental complement gives absolute determinant $\det M_{2,3}=36$ for the full Hodge lattice, hence the four classes span a sublattice of index one. Substituting $[\mathcal Z]=2h^2-t$ in the four formulas for $\Gamma^*$ above and taking adjoints with respect to the two intersection forms gives the formulas in the statement.

It remains to compare these graph classes with the strict transforms. The surface $S_L$ is cut by two general hyperplanes and $Y$ by a general section of the globally generated dual kernel bundle of $M$ of rank two. On the complement of the common open set in $W$, which has dimension at most three, the corresponding vanishing conditions have codimension two in the parameter space at each fixed point. Thus, the general inverse images have no additional surface component there, and $\Gamma_*h^2=[S'_L]$, $\Gamma_*[Y]=[Y']$.

For the scroll, its intersection with the plane is transverse by Proposition~\ref{transforms}. We claim that its transform in $\widetilde X$ meets $K_x$ in at most finitly many points. Above $P\cap T$ this follows because the section of $K_x$ maps isomorphically onto $p(D_F)$. For the dimension count let $\mathcal A$ be the space of alternating matrices allowed as a single coefficient of $M(u,0)$. It has dimension $12$, since $p,r$ each contribute three entries and $Q$ contributes six. In fixed coordinates the three coefficient matrices vary independently, so the data space has dimension $m=36$. Let $\mathcal B$ parametrize pairs consisting of these data and a two dimensional subspace $I$ isotropic for every matrix in the presentation. For an $I$ in the five dimensional family of Proposition~\ref{transforms}, restriction to $\bigwedge^2 I$ is a nonzero linear functional on $\mathcal A$, after choosing a basis of $I$. Indeed, $\mathcal A$ and the three dimensional space of forms $M(0,z)$ together span all alternating forms on $\mathbb C^6$, and the latter space vanishes on $I$. Each coefficient must therefore belong to a hyperplane of dimension $11$. Over this irreducible family $\mathcal B$ is a vector bundle of dimension
\[
 \dim\mathcal B=5+3\cdot11=m+2 .
\]

The general Pl\"ucker intersections in the proof of Proposition~\ref{transforms} show that $\mathcal B$ dominates the coefficient space. To count triples with a point outside $P$, fix $u\in D_F$ and $x=[u:z]$ on the ruling of $\mathcal Z$ above $u$. The kernel equation $p\times z=Qp$ gives $M(u,z)(p,0)=(0,p\times z-Qp)=0$. Among the five dimensional family of $I$ isotropic for the plane, the condition $I\cap\ker M(x)\ne0$ cuts out a locus of dimension at most two. Indeed, for a vector $(c,d)$ of this kernel with $c,d$ independent, their span specifies $B$, and the Lagrangian planes in $B\oplus B$ containing $(c,d)$ form a pencil. There are only finitely many $[(c,d)]$ with dependent columns in $\mathbb P(\ker M(x))$. Otherwise this line in the Segre variety would lie entirely in the first summand or in $\langle p\rangle\oplus\langle p\rangle$, since it contains $(p,0)$. The first possibility contradicts $\ker A(p)=\langle p\rangle$, and the second would put $(0,p)$ in the kernel, although the first block of $M(x)(0,p)$ is $2Qp$. For general data $Q(u)p(u)$ never vanishes, since vanishing at fixed $u$ imposes three independent conditions. For each of the finitely many dependent pairs, $B$ varies in at most a pencil, giving the same dimension bound.

Over the open subset of $\mathcal B$ where the standing generality assumptions hold, let $\mathcal I$ parametrize the triples obtained by choosing in addition a point $x\in(T\cap\mathcal Z)\setminus P$. To bound its dimension, first choose $[u]$ in the base and then the value $M(u,0)$. For fixed $u$ there are $11$ parameters for this matrix, since, once $p(u)\ne0$ is chosen, $F(u)=0$ is one nonzero linear equation on the entries of $Q(u)$. The matrix fixes the ruling above $u$, so choosing $x$ adds one parameter and the preceding argument leaves at most two for $I$. At this point, $M(u,0)$ already vanishes on $I\times I$. Indeed, the restriction of $M(x)$ to the two dimensional space $I$ has a nonzero kernel and is alternating, and $M(x)-M(u,0)$ is a form from $P$. Completing $u$ to a basis of $\mathbb C^3$, we may still choose the other two coefficient matrices independently in $\mathcal A$. For each one, vanishing on $I\times I$ is the nonzero linear condition just described, so each lies in its own $11$ dimensional hyperplane. We obtain
\[
 \dim\mathcal I\ \leq\ 2+11+1+2+2\cdot11
       =m+2=\dim\mathcal B .
\]
The fiber dimension theorem now shows that a general pair in $\mathcal B$ has at most finitely many such points $x$. The two successive blowups have one dimensional exceptional fibers, so the proper intersections with their centers leave the strict transform as the sole surface component. This proves $[T']=\Gamma_*[T]$.

For the plane, the projection formula gives $(\Gamma_*[P])h_1^2=[P](h^2-[P])=-2$, while an effective surface has nonnegative degree over the first plane. This proves the last assertion.
\end{proof}

The same computation distinguishes the inverse images of the surfaces from the action on their classes. By Corollary~\ref{surface-classes} and the formulas for $\Gamma^*$ in Proposition~\ref{graph}, one has $\Gamma^*[R_-]=3h^2$. By Proposition~\ref{inverse-surfaces}, the restriction of the inverse map to the surface itself has degree three onto $P$. The ruled surfaces in Proposition~\ref{resolution} also give the indeterminacy loci. Outside $P$ the cubics representing $\Phi$ vanish simultaneously precisely in $\mathcal Z\setminus P$, and all vanish along $P$. The common zero set of the inverse coordinates is $K_v$. Both sets have codimension two. A regular extension at a common zero would write the given tuple as a multiple of a regular tuple with one invertible entry. The multiplier would be a regular function vanishing at the point, and any local divisor of its zeros would be fixed by the whole system. Thus, the indeterminacy sets of $\Phi$ and $\Phi^{-1}$ are respectively $P\cup \mathcal Z$ and $K_v$, although the invertibility of the original fiber transformations was obtained over the smaller open set $F\ne0$.

\begin{rmk}
The lattice comparison also gives a geometric interpretation of the parity condition in \cite[Proposition~3.7]{Singh26}. Let $n\geq 3$ be odd, let $X$ be very general in $\mathcal C_{2,n}$, and consider a compatible Verra fourfold with smooth discriminant sextics. Denote its two discriminant K3 surfaces by $S_1,S_2$, ordered so that the first projection corresponds to projection from the plane in $X$. The Brauer class of $S_1$ is nontrivial, since the residual quadric class $h^2-[P]$ pairs evenly with $M_{2,n}$. Viewing this Brauer class as a homomorphism from the transcendental lattice $T(S_1)=\operatorname{NS}(S_1)^\perp$ to $\mathbb Z/2\mathbb Z$, we denote its kernel by $T$. This is an index two sublattice of $T(S_1)$, isometric, up to sign, to $M_{2,n}^\perp$ in $H^4(X,\mathbb Z)$ \cite[\S1.7]{GalluzzivanGeemen26}, and \cite[Lemma~5.2]{JMM26} gives an integral Hodge isometry $T(V_4)\simeq T^{-}(-1)$.

The three nonzero elements of order two in $M_{2,n}^\vee/M_{2,n}$ are represented by
\[
 \frac{h^2+[P]}{2},\qquad \frac{t}{2},\qquad
 \frac{h^2+[P]+t}{2}.
\]
Their squares are respectively $2$, $\frac{n}{2}$ and $3+\frac{n}{2}$, so only the first is integral. By unimodularity, the discriminant pairings of $M_{2,n}$ and its orthogonal complement are opposite. Hence, $T^\vee/T$ contains at most one nonzero isotropic element of order two, and the even overlattice $T(S_1)$ gives such an element. The polarization of $S_1$ has divisibility one by the proof of \cite[Proposition~8.7]{JMM26}. The periods of cubic fourfolds with the prescribed marking fill an open subset of the corresponding period domain \cite[\S2.2]{Hassett00}, \cite[\S4]{YangYu23}. Since $O(T)$ is countable, and a nonscalar isometry can preserve the period line only if that line lies in one of its proper eigenspaces, the only Hodge isometries of $T$ at a very general period are $\pm\mathrm{id}$. It follows from \cite[Lemma~5.6(b)]{JMM26} that the Brauer class of $S_2$ vanishes. For $n=3$, the surfaces $R_+(\ell)$ and $R_-(\ell)$ exhibit explicitly the rational sections of the second projection predicted by this calculation.
\end{rmk}

\section{Recovering a Pfaffian presentation}\label{converse}

Let us now start with a smooth Verra fourfold $V_4$ containing a smooth surface $R$. In the construction of Theorem~\ref{surface}, the two plane systems in \eqref{systems} remember how each marked point of a conic determines a line through the center of projection. We use this incidence to recognize the branch equation from the marked surface and to recover a Pfaffian presentation from the pair.

\begin{defn}\label{incidence}
Suppose that the restriction of the second projection to $R$ is the blow down morphism from the blowup of the second plane at four points in general position, of which we distinguish one, denoted by $o_0$. Write $L$ for the pullback of a line and $E_0,E_1,E_2,E_3$ for the exceptional curves. We require the first projection to be dominant, with pullback of a line equal to $L_u=3L-2E_0-E_1-E_2-E_3$. As an additional condition on these two plane systems, we say that they satisfy a \emph{nondegenerate incidence relation} if there exists an invertible constant matrix $J$ such that their image in the product is contained in $\{{}^tuJy=0\}$. Such a relation identifies one plane with the dual of the other.
\end{defn}

\begin{prop}\label{reconstruct}
Suppose that $R\subset V_4$ has the plane systems and satisfies the incidence relation of Definition~\ref{incidence}. After choosing coordinates, the branch equation of $V_4$ takes the form
\begin{equation}\label{rec-f}
 f(u,y)={}^tyQ(u)^*y-({}^tuy)({}^tr(u)y),
\end{equation}
where $Q$ is symmetric and the entries of $Q$ and $r$ are linear in $u$. With $p(u)=u$, the surface $R$ is one of the two lifts in \eqref{lifts}. These data give a Pfaffian cubic equation with a plane by \eqref{pf}. If the recovered coefficients define a smooth cubic fourfold $X$, then $X\in\mathcal C_{2,3}$. If, in addition, $F\not\equiv0$, the map of Theorem~\ref{phi} gives a birational map from $X$ to the given $V_4$.
\end{prop}

\begin{proof}
Choose coordinates in which $A={}^tuy$ is the incidence form and $o_0=[0:0:1]$. Writing $y=[v:w:z]$, the first projection is given by three cubics $c(y)$ with the prescribed base points. Since ${}^tyc(y)=0$, the Koszul relations of $v,w,z$ give $c=y\times b$ for a column of quadratics $b$. We may subtract a linear multiple of $y$ from $b$ so that its last entry contains only $v,w$. The first two entries of $y\times b$ vanish to order at least two at $o_0$, which then forces the other entries of $b$ to be binary quadratics as well. Thus, the second incidence equation ${}^tub=0$ can be written as
\begin{equation}\label{rec-g}
 g=a(u)w^2-2d(u)vw+e(u)v^2=0 .
\end{equation}
The image $G$ of $R$ in the product is the complete intersection $A=g=0$. Indeed, these equations determine $u$ uniquely wherever $c(y)\ne0$, while over each base point they cut out a line. Their intersection is consequently generically reduced with a unique component of dimension two, and a complete intersection has no embedded components. The map $R\longrightarrow G$ is finite since the double cover is finite, and is birational by the second projection, so $R$ is the normalization of $G$.

The part of the covering coordinate that distinguishes points of this normalization can be read directly from \eqref{rec-g}. On $v\ne0$ set
\[
 \zeta=z\left(\frac{aw}{v}-d\right),\qquad \zeta^2=z^2(d^2-ae).
\]
The square is regular, so $\zeta$ extends to a section of $H=L_u+L$ by normality. Over $o_0$ the exceptional curve $E_0$ maps to the line $u_2=0$ with degree two, since the map to $G$ is finite and $L_u\cdot E_0=2$. On the chart $z=1$ of the second plane, take the blowup chart $v=\varepsilon$, $w=\varepsilon\delta$. Here $E_0$ is given by $\varepsilon=0$ and $\delta$ records the tangent direction at $o_0$. Dividing the pullback of \eqref{rec-g} by $\varepsilon^2$ gives $a(u)\delta^2-2d(u)\delta+e(u)=0$. Over a general point of $u_2=0$ its two roots are distinct, and $\zeta=a(u)\delta-d(u)$ takes opposite values there.

The bilinear forms restrict to eight independent sections, since $G$ has only one equation of bidegree $(1,1)$. Together with $\zeta$ they span $H^0(R,H)$, whose dimension is nine by the calculation in Theorem~\ref{surface}. We can therefore write $\sigma=\alpha \zeta+B$ on $R$ for a bilinear form $B$ and a scalar $\alpha\ne0$, as $\sigma$ separates the two points above a general point of the line. Their $\sigma$ values have the same square. Comparing $(\alpha \zeta+B)^2$ with $(-\alpha \zeta+B)^2$ shows that the coefficient of $z$ in $B$ vanishes on $u_2=0$. Subtracting a multiple of $A$, we may write $B=vn-wm$ for linear forms $m,n$ in $u$.

We can now complete the quadratic form on the marked line to a form on the plane. We choose its upper left block to recover $\alpha g$ on that line and its mixed entries $m,n$ to recover the bilinear part $B=vn-wm$ of the covering coordinate. Let
\[
 Q'=\begin{pmatrix}\alpha a&\alpha d&m\\ \alpha d&\alpha e&n\\m&n&0\end{pmatrix},
 \qquad s={}^t(-w,v,0),\qquad j={}^t(-z,0,v).
\]
These columns span the line represented by $y$ on $v\ne0$, with $s\times j=vy$. Since ${}^tsQ's=\alpha g$ and $\displaystyle\frac{{}^tsQ'j}{v}=\sigma$ on $R$, the determinant of the restriction of $Q'$ to their span gives ${}^ty(Q')^*y=-\sigma^2=f$ on $G$. It follows that
\[
 f-{}^ty(Q')^*y=AB'+g h,
 \qquad \deg B'=(1,1),\quad \deg h=(1,0).
\]
Indeed the first term of the Koszul resolution of the ideal of $G$, twisted by $\mathcal O(2,2)$, is $\mathcal O(0,-1)$ and has vanishing first cohomology. Replacing the last diagonal entry of $Q'$ by $\frac{h}{\alpha}$ adds $gh$ to the adjugate form. The resulting matrix $Q$, together with $r$ defined by $B'=-{}^tr(u)y$, gives \eqref{rec-f}.

Finally, on $G$ we have $u\times s=-u_2y$ and ${}^tuQs=u_2\sigma$ on the chosen lift, since $u$ is a linear combination of $s,j$ with coefficient $\frac{u_2}{v}$ on $j$. Thus, the marked point $[s]$ of the line $\{s_2=0\}$ gives precisely one of the two lifts in \eqref{lifts}. On the irreducible open subset of the coefficient space of \eqref{pf} parametrizing smooth cubics, the general member belongs to $\mathcal C_{2,3}$ by \cite[\S3.6 and Propositions~3.5,~3.7]{GalluzzivanGeemen26}. The closedness of $\mathcal C_{2,3}$ in the moduli space of smooth cubic fourfolds therefore puts the image of the entire smooth open subset in $\mathcal C_{2,3}$. This applies to the recovered coefficients whenever their cubic is smooth. The coordinate identities of Theorem~\ref{phi} then give the asserted birational map when $F\not\equiv0$.
\end{proof}

The incidence relation concerns the two plane systems on $R$. In particular, it forces the distinguished exceptional curve $E_0$ to cover a line twice, while the complete system of quadratics on $E_0\simeq\mathbb P^1$ embeds it as a conic. The reconstruction establishes the existence of a presentation for every pair satisfying Definition~\ref{incidence}. The smoothness is an open condition on the recovered coefficients and must be checked for the presentation of a given pair.

\end{document}